\documentclass[11pt,a4paper]{article}

\usepackage[T1]{fontenc}
\usepackage{float}
\usepackage{lmodern}
\usepackage{amsmath,amssymb,amsthm}
\usepackage[a4paper,margin=1in]{geometry}
\usepackage{microtype}
\usepackage{graphicx}
\usepackage{booktabs}
\usepackage{xurl}
\usepackage[hidelinks]{hyperref}
\usepackage[backend=biber, sorting=none]{biblatex}
\theoremstyle{plain}
\newtheorem{theorem}{Theorem}
\newtheorem{lemma}[theorem]{Lemma}

\newtheorem{corollary}[theorem]{Corollary}
\theoremstyle{definition}

\theoremstyle{remark}

\numberwithin{equation}{section}

\newcommand{\E}{\mathbb{E}}
\newcommand{\D}{\mathcal{D}}
\newcommand{\B}{\mathcal{B}}

\title{Large induced subgraphs with all degrees congruent to $1$ modulo $k$}
\author{Kyuwon Oh\thanks{\raggedright Department of Mathematical Sciences, KAIST,
Daejeon 34141, Republic of Korea.
Email: \texttt{hrk0403@kaist.ac.kr}.}}
\date{December 8, 2026}

\begin{document}
\maketitle

\begin{abstract}
    For an integer $k \ge 2$, let $f(G,1,k)$ denote the maximum order of an induced subgraph of $G$ whose degrees are all congruent to $1$ modulo $k$. Lower bounds on $f(G,1,k)$ for $n$-vertex bipartite graphs $G=(A \cup B,E)$ with no isolated vertices have been studied for a long time. In 2023, Hunter proved an asymptotic linear lower bound $(1/3-o(1))n/k$ as $k \rightarrow \infty$. We improve this to the asymptotically sharp bound $(1-o(1))n/k$ whenever $\log(\Delta(G)/\delta(G))=o(k)$. We also obtain the same lower bound when $|B|=o(n\delta(G)/(k+\delta(G)))$. In addition, we give counterexamples to the exact lower bound $f(G,1,k) \ge n/k$ for $k\in\{2,3,4\}$.
\end{abstract}

\section{Introduction}

For a graph $G$ with $n$ vertices and integers $q > r \ge 0$, let $f(G,r,q)$ be the maximum order of an induced subgraph $H$ of $G$ such that $d_H(v) \equiv r \pmod q$ for every $v \in V(H)$. Questions about the behavior of $f(G,r,q)$ have a long history. A folklore result of Gallai implies $f(G,0,2) \ge |V(G)|/2$ \cite{Lovasz1993}. The problem for $f(G,1,2)$ was studied by Caro \cite{Caro1994} and Scott \cite{Scott1992, Scott2001}. Ferber and Krivelevich \cite{FerberKrivelevich2022} proved that for every graph with no isolated vertices, $f(G,1,2) \ge |V(G)|/10000$. More general questions with $q \ge 2$ have been studied both in random graphs \cite{FerberHardimanKrivelevich2023} and in bipartite graphs \cite{Hunter2023}. In this note, we focus on bipartite $G$ and $f(G,1,k)$ $(k \ge 2)$. 

Let $\B$ be the class of all nonempty bipartite graphs with no isolated vertices. All asymptotic statements are taken as \(k\to\infty\), with
the graph \(G\) and its parameters allowed to depend on \(k\).
Scott \cite{Scott2001} proved 
\[
\dfrac{1}{2^k + k +1} \le \inf_{G \in \B} \dfrac{f(G,1,k)}{|V(G)|} \le \dfrac{1}{k}.
\]
Hunter \cite{Hunter2023} improved the lower bound to 
\[
\inf_{G \in \B} \dfrac{f(G,1,k)}{|V(G)|} \ge \dfrac{1/3-o(1)}{k}.
\]
Note that the upper bound follows from $f(K_{k,k},1,k)=|V(K_{k,k})|/k$. Hunter's result determines the correct order of magnitude of $\inf_{G \in \B} f(G,1,k)/|V(G)|$, but these bounds leave a gap between the asymptotic leading constants $1/3$ and $1$.

We identify several conditions on bipartite graphs $G$ under which $f(G,1,k)\ge(1-o(1))|V(G)|/k$.
Note that our results do not improve the universal lower bound for
arbitrary bipartite graphs. 

Our first theorem shows that the leading constant is improved to \(1\) when the maximum degree is subexponential in \(k\).

\begin{theorem}\label{thm:max-degree}
Let \(k\ge2\), and let \(G=(A\cup B,E)\in\B\) have \(n\) vertices.
If \(\log\Delta(G)=o(k)\), then
\[
    f(G,1,k)\ge (1-o(1))\frac{n}{k}.
\]
The leading constant $1$ is best possible. Moreover, if \(f(G,1,k)<n/k\) for such $G$, then
\[
    \bigl||A|-|B|\bigr|=o(n).
\]
\end{theorem}
\noindent The proof of Theorem~\ref{thm:max-degree} follows the private neighbor construction of Scott and Hunter \cite{Scott2001, Hunter2023}. We iteratively choose minimal dominating sets on one side of the bipartition and remove the corresponding sets of private neighbors from the other. Each removed set has size at most $f(G,1,k)/2$. Hunter treats the low and high degree vertices separately, using dyadic sampling for the former and a different random sampling argument for the latter. We instead apply the dyadic sampling argument to all remaining vertices.

Our second theorem addresses how degrees of vertices are spread. Define
\[
\rho(G):=\dfrac{\Delta(G)}{\delta(G)}.
\]

\begin{theorem}\label{thm:degree-distribution}
    Let $k \ge 2$, and let $G \in \B$ have $n$ vertices.
    If $\delta(G) > 4e^2k$, then
    \[
    f(G,1,k) \ge \dfrac{n}{4e^2(1+\lfloor \log_2 \rho(G) \rfloor )}.
    \]
\end{theorem}

In the proof of Theorem~\ref{thm:degree-distribution}, we sample vertices from one side of the bipartition and
retain vertices on the other side having a unique selected neighbor.
After adjusting the number of leaves in each component, this produces a large induced star forest whose degrees are all \(1\) modulo \(k\). We partition the degrees into dyadic ranges starting at \(\delta(G)\), apply the sampling argument on each range, and sum over the \(O(1+\log\rho(G))\) ranges. Together with Theorem~\ref{thm:max-degree}, this gives the following corollary.

\begin{corollary}\label{cor:rho-bound}
Let \(k\ge2\), and let \(G\in\B\) have \(n\) vertices.
If \(\log\rho(G)=o(k)\), then
\[
    f(G,1,k)\ge (1-o(1))\frac{n}{k}.
\]
The leading constant \(1\) is best possible.
\end{corollary}

We next obtain the same asymptotic lower bound for graphs
with an unbalanced bipartition.

\begin{theorem}\label{thm:unbalanced}
Let $k \ge 2$, and let $G=(A\cup B,E)\in\B$ have $n$ vertices. If $|B|=o(n\delta(G)/(k+\delta(G)))$, then
\[
    f(G,1,k)\ge (1-o(1))\frac{n}{k}.
\]

\end{theorem}

To prove Theorem~\ref{thm:unbalanced}, we first prove $(k+1)f(G,1,k) \ge |N_G(X)|-(k-1)|X|$ for any $X \subseteq B$. This is shown by conditional sampling and Vandermonde's identity. We then choose a sampling probability that balances the contribution from $|N_G(X)|$ against the loss from $|X|$. 

The family $K_{k,k}$ shows that the leading constant $1$ cannot be increased in Theorem~\ref{thm:max-degree} or Corollary~\ref{cor:rho-bound}. However, these asymptotic results still do not imply the exact bound. Hunter noted \cite{Hunter2023} that it remained open whether $\inf_{G \in \B} f(G,1,k)/|V(G)|=1/k$ for every $k \ge 2$. Wang and Wu \cite{Wang2024} subsequently disproved this for $k=2$, constructing $G \in \B$ with $f(G,1,2)/|V(G)|=3/7$. We give another counterexample for $k=2$, with a smaller ratio, and counterexamples for $k=3$ and $k=4$.
\begin{theorem}\label{thm:counterexample}
    There are $G_2,G_3,G_4 \in \B$ such that
    \[
    \begin{aligned}
        |V(G_2)|&=11, & f(G_2,1,2)&=4,\\
        |V(G_3)|&=16, & f(G_3,1,3)&=5,\\
        |V(G_4)|&=26, & f(G_4,1,4)&=6.
    \end{aligned}
    \]
    In particular, $f(G_k,1,k)<|V(G_k)|/k$ for each $k\in\{2,3,4\}$.
\end{theorem}

Throughout this note, all graphs $G$ are finite and simple. We write $n:=|V(G)|$, $d(v):=|N(v)|$ and $d_W(v):=|N(v) \cap W|$, and denote the maximum and minimum degrees of $G$ by $\Delta(G)$ and $\delta(G)$, respectively. 


\section{Subexponential $\Delta(G)$}\label{sec:max-degree-bound}
For $k \ge 2$ and real $x \ge 1$, define 
\[
\D(k,x):=k-1+2e^2(1+ \lfloor \log_2 x \rfloor).
\]

\begin{lemma}\label{lem:main-degree}
    Let $k \ge 2$ and let $G=(A \cup B,E) \in \B$. Then
    \[
    2\max\{|A|,|B|\} \le \D(k,\Delta(G))f(G,1,k).
    \]
    In particular,
    \[
    f(G,1,k) \ge \dfrac{n}{\D(k,\Delta(G))}.
    \]
\end{lemma}

\begin{proof}
Write $\Delta=\Delta(G)$ and assume $|A| \ge |B|$. Set $A_1=A$ and $W_0=B$. For $1 \le i \le k-1$, choose an inclusion-minimal subset $W_i \subseteq W_{i-1}$ that dominates $A_i$. By minimality, each $w \in W_i$ has a private neighbor $s_i(w) \in A_i$, meaning that $N(s_i(w)) \cap W_i = \{w\}$. Put
\[
S_i:=\{s_i(w):w \in W_i\}, \qquad A_{i+1}:=A_i \setminus S_i.
\]
The construction can be continued since $W_i$ dominates $A_{i+1}$. If $A_i=\varnothing$, we take $W_i=S_i=\varnothing$. Since each graph $G[W_i \cup S_i]$ is an induced matching, $2|S_i|=2|W_i| \le f(G,1,k)$. By construction, the sets $S_1, \ldots,S_{k-1}$ are pairwise disjoint. Write $W:=W_{k-1}$ and $T:=A_k$. Then
\begin{equation}\label{eqn:2.1}
|A| \le \dfrac{k-1}{2}f(G,1,k)+|T|.
\end{equation}
It remains to bound $|T|$. The set $W$ dominates $T$, so $1 \le d_W(v) \le \Delta$ for every $v \in T$. Partition $T$ into the sets
\[
T_j:=\left\{v \in T:2^j \le d_W(v) < 2^{j+1}\right\}, \qquad 0\le j \le \lfloor \log_2 \Delta \rfloor.
\]
Fix $j$ and choose $U \subseteq W$ by including each vertex independently with probability $q=2^{-j}$. For each $v \in T_j$, if $j=0$, then $d_W(v)=1$ and $d_U(v)=1$ with probability $1$. If $j \ge 1$, then $d_W(v)q \ge 1$ and $d_W(v)-1 \le 2/q-2$. Thus
\[
\Pr(|N(v) \cap U|=1)=d_W(v)q(1-q)^{d_W(v)-1}\ge(1-q)^{2/q-2}\ge e^{-2}.
\]
The last inequality follows from $\ln(1-q) \ge -q/(1-q)$. Let
\[
R_U:=\{v \in T_j:d_U(v) \equiv 1 \pmod k\}.
\]
Since the event \(d_U(v)=1\) is contained in the event defining \(R_U\), linearity of expectation gives $\E|R_U| \ge e^{-2}|T_j|$. Fix a choice of $U$ for which $|R_U| \ge e^{-2}|T_j|$. For each $u \in U$, choose $r_u \in \{0, \ldots, k-1\}$ such that $d_{R_U}(u)+r_u \equiv 1 \pmod k$. Since $U \subseteq W_{k-1} \subseteq W_i$, the vertex $s_i(u)$ has $u$ as its unique neighbor in $U$. As $S_i$ are pairwise disjoint, we may adjust the degrees of the vertices of $U$ independently. For each $u$, add any $r_u$ vertices from $\{s_1(u), \ldots, s_{k-1}(u)\}$. Let $P$ be the set of vertices added in this way.

In \(H=G[U\cup R_U\cup P]\), every \(v\in R_U\) has $d_H(v)=d_U(v)\equiv1\pmod k$.
For every \(u\in U\), $d_H(u)=d_{R_U}(u)+r_u\equiv1\pmod k$.
Finally, every vertex of \(P\) has degree exactly \(1\) in \(H\).
Thus every degree in \(H\) is congruent to \(1\) modulo \(k\) and $f(G,1,k) \ge |V(H)| \ge |R_U| \ge e^{-2}|T_j|$. Summing over the degree classes gives
\[
|T| \le e^2 f(G,1,k)(1+\lfloor \log_2 \Delta \rfloor ).
\]
Together with \eqref{eqn:2.1}, this yields
\[
n\le2|A| \le \D(k,\Delta)f(G,1,k).
\]
\end{proof}

\begin{proof}[Proof of Theorem~\ref{thm:max-degree}]
    The first assertion follows from $\D(k,\Delta(G))=k+o(k)$ and Lemma~\ref{lem:main-degree}. $f(K_{k,k},1,k)=|V(K_{k,k})|/k$ shows that the asymptotic lower bound is best possible. For the second, use $2 \max\{|A|,|B|\}=n+\bigl||A|-|B|\bigr|$ and Lemma~\ref{lem:main-degree} to obtain
    \[
    \bigl||A|-|B|\bigr|<\left(\dfrac{\D(k,\Delta(G))}{k}-1 \right)n=o(n).
    \]
\end{proof}


\section{Subexpoenetial $\Delta(G)/\delta(G)$}\label{sec:almost-regular}
We use a unique-neighbor sampling argument to generate an induced star forest. This is closely related to the constructions of induced star forests used in~\cite{KostochkaRaspaudXu,BradshawClowXu}. Here, we adapt the technique by trimming the leaves of each star.
\begin{lemma}\label{lem:degree}
    Let $k \ge 2$ and $G \in \B$. For any $0<q<1$, 
    \[
    2f(G,1,k) \ge \sum_{v \in V(G)} d(v)q(1-q)^{d(v)-1}-(k-2)qn.
    \]
\end{lemma}

\begin{proof}
    Let $G=(A \cup B,E) \in \B$. For an arbitrary set $X \subseteq B$, let
    \[
    Z:=\{v \in A: d_X(v)=1\}.
    \]
    For each $x \in X$, put $Z_x =\{z \in Z:N(z) \cap X=\{x\}\}$. If $|Z_x|=0$, discard $x$. Otherwise, retain $x$ and any 
    \[
    t_x:=1+k \left\lfloor \dfrac{|Z_x|-1}{k} \right\rfloor
    \]
    vertices of $Z_x$. The resulting induced subgraph is a disjoint union of stars $K_{1,t_x}$, all of whose degrees are congruent to $1$ modulo $k$. Since $t_x \ge |Z_x|-(k-1)$, each nonempty star contributes at least $|Z_x|-(k-2)$ vertices. Empty stars contribute $0$, which is at least $-(k-2)$. Therefore, for every $X \subseteq B$,
    \begin{equation}\label{eqn:3.1}
    f(G,1,k) \ge |Z|-(k-2)|X|.
    \end{equation}
    Now choose each vertex of $B$ independently with probability $q$, where $0<q<1$. For $v \in A$, the probability that $v \in Z$ is $d(v)q(1-q)^{d(v)-1}$. Thus,
    \begin{equation}\label{eqn:3.2}
    \E |Z| = \sum_{v \in A} d(v)q(1-q)^{d(v)-1}, \qquad \E |X|=q|B|.
    \end{equation}
    Taking expectations in \eqref{eqn:3.1} and using \eqref{eqn:3.2} gives
    \begin{equation}\label{eqn:3.3}
    f(G,1,k) \ge \sum_{v \in A} d(v)q(1-q)^{d(v)-1}-(k-2)q|B|.
    \end{equation}
    By symmetry, we have
    \begin{equation}\label{eqn:3.4}
    f(G,1,k) \ge \sum_{v \in B} d(v)q(1-q)^{d(v)-1}-(k-2)q|A|.
    \end{equation}
    Adding \eqref{eqn:3.3} and \eqref{eqn:3.4} gives the result. 
\end{proof}

\begin{proof}[Proof of Theorem~\ref{thm:degree-distribution}]
Write \(\Delta:=\Delta(G)\), \(\delta:=\delta(G)\), and
\(\rho:=\Delta/\delta\). For \(0\le i\le \left\lfloor \log_2\rho\right\rfloor\) define
\[
    V_i
    :=
    \left\{
        v\in V(G):
        2^i\delta
        \le d(v)
        <
        2^{i+1}\delta
    \right\}.
\]
Since $\delta\le d(v)\le\Delta=\rho\delta<2^{1+\left\lfloor\log_2\rho\right\rfloor}\delta$, the sets \(V_0,\ldots,V_{\left\lfloor \log_2\rho\right\rfloor}\) partition \(V(G)\). For each \(0\le i\le \left\lfloor \log_2\rho\right\rfloor\), set $q_i:=2^{-i}/\delta$. Since \(\delta\ge2\), we have \(0<q_i\le1/2\).
Applying Lemma~\ref{lem:degree} with \(q=q_i\), we obtain
\[
    2f(G,1,k)
    \ge
    \sum_{v\in V(G)}
    d(v)q_i(1-q_i)^{d(v)-1}
    -(k-2)q_i n.
\]
For every \(v\in V_i\), $d(v)q_i \ge 1$ and $d(v)-1 \le 2/q_i-2$. Hence
\[
    d(v)q_i(1-q_i)^{d(v)-1}
    \ge
    (1-q_i)^{2/q_i-2} 
    \ge e^{-2},
\]
where the last inequality follows from $\ln(1-q_i)\ge-q_i/(1-q_i)$. Therefore
\[
    \begin{aligned}
    2f(G,1,k)
    &\ge \sum_{v \in V_i} d(v)q_i(1-q_i)^{d(v)-1}+\sum_{v \notin V_i} d(v)q_i(1-q_i)^{d(v)-1}-(k-2)q_i n\\
    &\ge
    e^{-2}|V_i|
    -(k-2)q_i n.
    \end{aligned}
\]
Summing this inequality over \(i=0,\ldots,\left\lfloor \log_2\rho\right\rfloor\) gives
\[
    2(1+\left\lfloor \log_2\rho\right\rfloor)f(G,1,k)
    \ge
    e^{-2}n
    -(k-2)n
    \sum_{i=0}^{\left\lfloor \log_2\rho\right\rfloor}q_i.
\]
Since
\[
    \sum_{i=0}^{\left\lfloor \log_2\rho\right\rfloor}q_i
    =
    \frac{1}{\delta}
    \sum_{i=0}^{\left\lfloor \log_2\rho\right\rfloor}2^{-i}
    <
    \frac{2}{\delta},
\]
we obtain
\[
    f(G,1,k)
    \ge
    \frac{
        e^{-2}-2(k-2)/\delta
    }{
        2(1+\left\lfloor \log_2\rho\right\rfloor)
    }n.
\]
Our assumption \(\delta>4e^2k\) implies
\[
    \dfrac{1}{e^2}-\frac{2(k-2)}{\delta}
    >
    \frac{1}{2e^2},
\]
and consequently
\[
    f(G,1,k)
    \ge
    \frac{n}{
        4e^2(1+\left\lfloor \log_2\rho\right\rfloor)
    }.
\]
\end{proof}

\begin{proof}[Proof of Corollary~\ref{cor:rho-bound}]
Write $\delta=\delta(G)$, $\Delta=\Delta(G)$, and $\rho=\Delta/\delta$. If \(\delta\le4e^2k\), then \(\Delta\le4e^2k\rho\). Lemma~\ref{lem:main-degree} gives
\[
    f(G,1,k)
    \ge
    \frac{n}{\D(k,4e^2k\rho)}
    =
    (1-o(1))\frac{n}{k},
\]
since \(\log_2\rho=o(k)\). Now assume $\delta >4e^2k$. Since \(1+\lfloor\log_2\rho\rfloor=o(k)\), the right-hand side of Theorem~\ref{thm:degree-distribution} exceeds \(n/k\) for all sufficiently large \(k\). This proves the result. $f(K_{k,k},1,k)=|V(K_{k,k})|/k$ shows that the asymptotic lower bound is best possible.
\end{proof}

Note that Corollary~\ref{cor:rho-bound}
generalizes the asymptotic lower bound in
Theorem~\ref{thm:max-degree}, since
\(\rho(G)\le\Delta(G)\) for every \(G\in\B\).

\begin{corollary}
For every \(0<\varepsilon<1\), there exists \(c_\varepsilon>0\)
such that the following holds for all sufficiently large \(k\).
If \(G\in\B\) and
\[
    f(G,1,k)
    <
    (1-\varepsilon)\frac{n}{k},
\]
then
\[
    \Delta(G)\ge 2^{c_\varepsilon k},\qquad
    \rho(G)\ge 2^{c_\varepsilon k},\qquad
    f(G,1,k)\ge 2^{c_\varepsilon k},\qquad
    n\ge k\cdot2^{c_\varepsilon k}.
\]
\end{corollary}

\begin{proof}
Fix \(0<\varepsilon<1\), and write \(\Delta:=\Delta(G)\),
\(\delta:=\delta(G)\), and \(\rho:=\Delta/\delta\).
Suppose that \(f(G,1,k)<(1-\varepsilon)n/k\).
If \(\delta\le4e^2k\), Lemma~\ref{lem:main-degree} yields
\[
\log_2\rho
=\log_2\Delta-\log_2\delta
\ge\frac{\varepsilon}{2e^2(1-\varepsilon)}k-O(\log k).
\]
If \(\delta>4e^2k\), Theorem~\ref{thm:degree-distribution} gives
\[
\frac{n}{4e^2(1+\lfloor\log_2\rho\rfloor)}
\le f(G,1,k)<(1-\varepsilon)\frac{n}{k},
\]
and hence
\[
\log_2\rho>\frac{k}{4e^2(1-\varepsilon)}-1.
\]
Thus in both cases
\[
\log_2\rho\ge \frac{\min\{2\varepsilon,1\}}{4e^2(1-\varepsilon)}k-O_\varepsilon(\log k).
\]
It follows that \(\rho\ge2^{a_\varepsilon k}\) for all
sufficiently large \(k\), where \(a_\varepsilon>0\).
Since \(\delta\ge1\), we also have \(\Delta\ge\rho\). Choose a vertex \(v\) of degree \(\Delta\), and let
\[
r:=1+k\left\lfloor\frac{\Delta-1}{k}\right\rfloor.
\]
For any \(R\subseteq N(v)\) with \(|R|=r\), the graph
\(G[\{v\}\cup R]\) is an induced star whose degrees are all
congruent to \(1\) modulo \(k\). Thus, $f(G,1,k)\ge r+1\ge\Delta-k+2\ge\Delta/2$ for all sufficiently large \(k\).
Finally, \(n>kf(G,1,k)/(1-\varepsilon)\).
Decreasing the exponent constant if necessary proves all four inequalities with a common \(c_\varepsilon>0\).
\end{proof}


\section{Unbalanced bipartitions} \label{sec:unbalanced}

We first prove the following lemma.

\begin{lemma}\label{lem:miracle}
    Let $k \ge 2$, and let $G=(A \cup B, E) \in \B$. For every $X \subseteq B$, 
    \[
    (k+1)f(G,1,k)\ge |N_G(X)|-(k-1)|X|.
    \]
\end{lemma}

\begin{proof}
The claim is immediate if \(X=\varnothing\), so assume $X \ne \varnothing$. Apply the private neighbor construction in the proof of Lemma~\ref{lem:main-degree} for $k-1$ rounds
to the induced graph on $X\cup N_G(X)$.
Let $W$ be the final dominating set and let $T$ be the remaining
set on the $A$ side. Each round removes at most $|X|$ vertices, thus
\[
|T|\ge |N_G(X)|-(k-1)|X|.
\]
By construction, each vertex of $W$ has $k-1$ available private neighbors outside $T$. Now choose \(J\) uniformly from \(\{0,\ldots,|W|\}\). Conditional on \(J=j\), choose \(U\) uniformly among the \(j\)-element subsets of \(W\). Fix $v \in T$. Since $W$ dominates $T$, we have $d_W(v) \ge 1$. By Vandermonde's identity, for every \(r\in\{0,\ldots,d_W(v)\}\),
\[
\Pr\bigl(d_U(v)=r\bigr)
=
\frac{1}{(|W|+1)\dbinom{|W|}{d_W(v)}}
\sum_{j=0}^{|W|}\dbinom{j}{r}\dbinom{|W|-j}{d_W(v)-r}
=
\frac{1}{d_W(v)+1}.
\]
Consequently,
\[
\Pr\bigl(d_U(v)\equiv1\pmod{k}\bigr)
=
\frac{\lceil d_W(v)/k\rceil}{d_W(v)+1}
\ge \frac{1}{k+1}.
\]
Retain the vertices of \(T\) satisfying this congruence and use
the private neighbors to correct the degrees of the vertices of \(U\).
By linearity of expectation, this gives \(f(G,1,k)\ge |T|/(k+1)\), proving Lemma~\ref{lem:miracle}.
\end{proof}

\begin{proof}[Proof of Theorem~\ref{thm:unbalanced}]
Write $\delta=\delta(G)$. The hypothesis is equivalent to
\[
    \frac{|B|}{n}+\frac{k|B|}{n\delta}=o(1).
\]
Set
\[
    \eta:=\frac{k|B|}{\delta|A|}, \qquad q=\min\left\{1,\frac{\eta^{-1/2}}{\delta}\right\}.
\]
Choose \(X\subseteq B\) by including each vertex independently
with probability \(q\). If \(q<1\), then every \(v\in A\) satisfies
\[
    \Pr\bigl(v\notin N_G(X)\bigr)
    =(1-q)^{d_G(v)}
    \le e^{-q\delta}
    =e^{-\eta^{-1/2}}.
\]
If \(q=1\), then \(N_G(X)=A\), since \(G\) has no isolated
vertices. Thus, in both cases,
\[
    \mathbb E|N_G(X)|\ge |A|\left(1-e^{-\eta^{-1/2}}\right),
    \qquad
    \mathbb E|X|=q|B|\le \frac{\eta^{-1/2}|B|}{\delta}.
\]
Taking expectations in Lemma~\ref{lem:miracle}, we obtain
\[
\begin{aligned}
    (k+1)f(G,1,k)
    &\ge \mathbb E|N_G(X)|-(k-1)\mathbb E|X|\\
    &\ge |A|\left(1-e^{-\eta^{-1/2}}\right)-\frac{k\eta^{-1/2}|B|}{\delta}\\
    &=|A|\left(1-e^{-\eta^{-1/2}}-\sqrt{\eta}\right).
\end{aligned}
\]
Since \(\eta=o(1)\), \(|A|=(1-o(1))n\) and
\(k+1=(1+o(1))k\). It follows that
\[
    f(G,1,k)\ge (1-o(1))\frac{n}{k}.
\]
\end{proof}


\section{Counterexamples to the exact \(1/k\) bound}\label{sec:small-counterexamples}

\begin{figure}[H]
    \centering
    \begin{minipage}{0.25\textwidth}
        \centering
        \includegraphics[width=\linewidth]{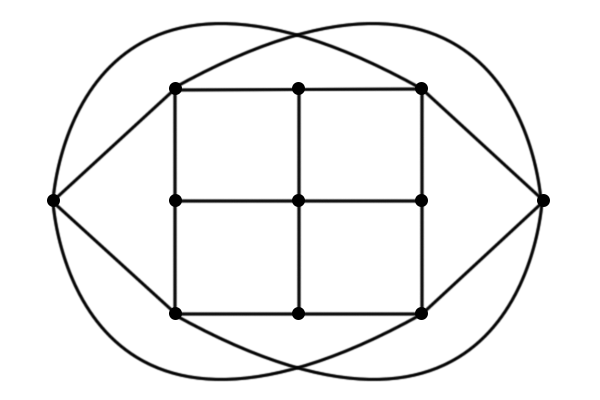}
        $(a)$ $G_2$
    \end{minipage}
    \begin{minipage}{0.25\textwidth}
        \centering
        \includegraphics[width=\linewidth]{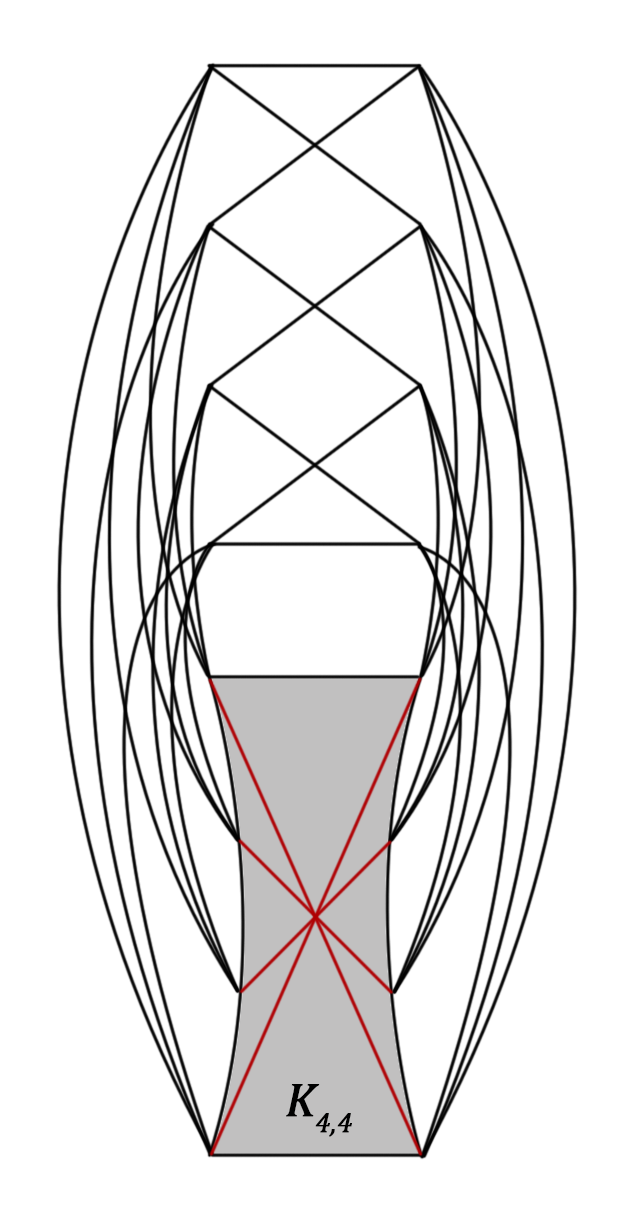}
        $(b)$ $G_3$
    \end{minipage}
    \begin{minipage}{0.25\textwidth}
        \centering
        \includegraphics[width=\linewidth]{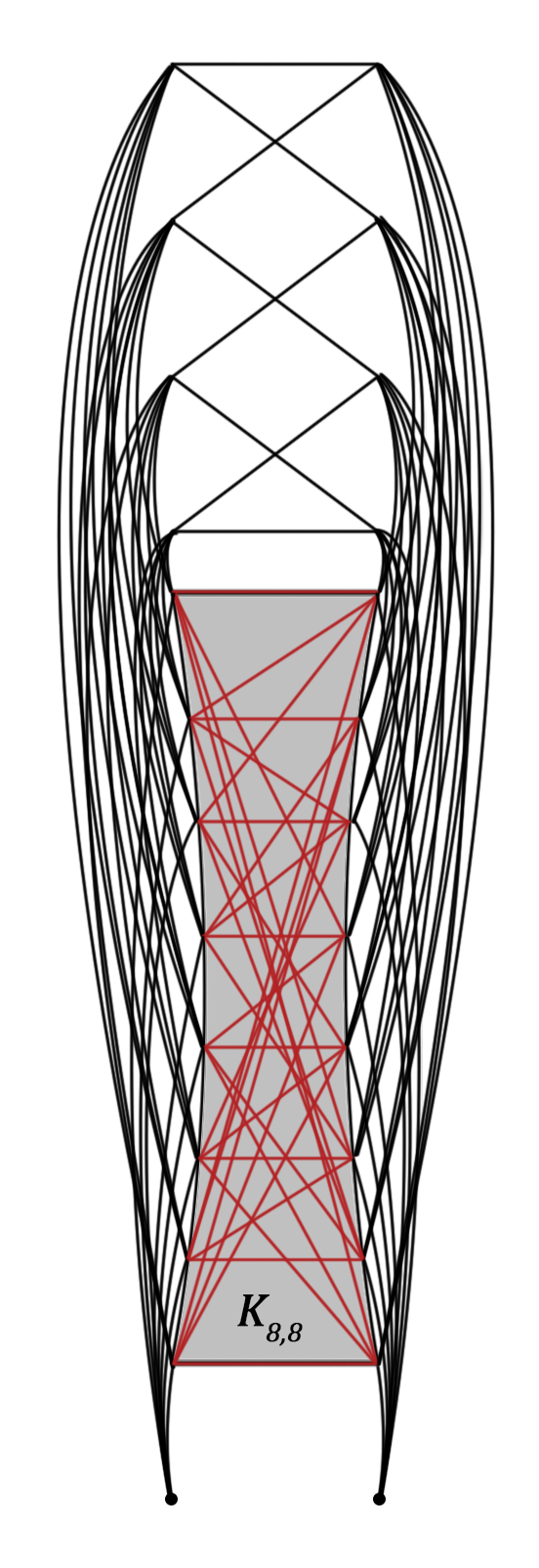}
        $(c)$ $G_4$
    \end{minipage}
    \caption{Counterexamples to the exact $1/k$ bound for $k=2,3,4$. Red edges indicate deleted edges and are not part of the graphs.}
    \label{fig:counterexamples}
\end{figure}

The graphs $G_2,G_3,G_4 \in \B$ are shown in Figure~\ref{fig:counterexamples}.

\begin{proof}[Proof of Theorem~\ref{thm:counterexample}]
The orders of \(G_2,G_3,G_4\) are \(11,16,26\), respectively. For each \(k\in\{2,3,4\}\), we perform an exhaustive search over all subsets \(S\subseteq V(G_k)\) and test whether \[ d_{G_k[S]}(v)\equiv1\pmod{k} \qquad\text{for every }v\in S. \] The largest feasible subsets have orders \(4,5,6\), respectively. Thus \[ f(G_2,1,2)=4,\qquad f(G_3,1,3)=5,\qquad f(G_4,1,4)=6, \] as claimed.
\end{proof} 

\noindent The graph data and verification code are available in the
\href{https://github.com/KyuwOh/induced-subgraph-verification/releases/tag/paper-v1}
{archived GitHub release}
(commit
\href{https://github.com/KyuwOh/induced-subgraph-verification/commit/ca24da5d802d1c00fb2cccb1ca03c79840b2a4fa}
{\texttt{ca24da5d802d1c00fb2cccb1ca03c79840b2a4fa}}).

\section*{Acknowledgements}
The author thanks Zach Hunter for suggesting the problem and for helpful discussions that initiated this work. The author also thanks Hyemin Kwon for discussions during the early stages of this project and Sang-il Oum for valuable comments and suggestions that improved the presentation of this note. The author acknowledges the use of ChatGPT-5.6 Sol to find the counterexample $G_4$ in Section~\ref{sec:small-counterexamples}, and ChatGPT-6 to shorten the proof of Lemma~\ref{lem:miracle} using Vandermonde's identity, improve the wording and presentation of the paper, and assist in checking the proofs for typographical, notational, and logical errors.

\printbibliography

\end{document}